\documentclass[11pt]{amsart}
\usepackage{amsthm}
\usepackage{tikz-cd} 
\usepackage{enumitem}
\usepackage{moreenum}
\usepackage{amssymb,verbatim}
\usepackage{upgreek}
\usepackage{xspace,cmap}
\usepackage{graphicx}
\usepackage{csquotes}
\usepackage{stmaryrd}
\usepackage[colorlinks,citecolor=blue,urlcolor=blue,linkcolor=blue]{hyperref}

\renewcommand{\restriction}{\mathbin\upharpoonright}   

\newtheorem*{theorem*}{Theorem}

\newtheorem*{question*}{Question}
\newtheorem*{conjecture*}{Conjecture}
\newtheorem{theorem}{Theorem}[section]

\newtheorem{claim}{Claim}[theorem]
\newtheorem{subclaim}{Subclaim}[claim]
\newtheorem{lemma}[theorem]{Lemma}
\newtheorem{cor}[theorem]{Corollary}

\theoremstyle{definition}

\newtheorem{definition}[theorem]{Definition}
\newtheorem{notation}[theorem]{Notation}

\newtheorem*{MAIN}{Main Theorem}

\theoremstyle{remark}
\newtheorem{remark}[theorem]{Remark}
\newcommand\HOD{\textnormal{HOD}}

\newcommand{\uB}{\Gamma^\infty}

\DeclareMathOperator{\Col}{Col}

\DeclareMathOperator{\id}{id}

    \newcommand{\one}{\mathop{1\hskip-3pt {\rm l}}\nolimits}

\makeatletter
\newcommand{\tpitchfork}{%
  \vbox{
    \baselineskip\z@skip
    \lineskip-.52ex
    \lineskiplimit\maxdimen
    \m@th
    \ialign{##\crcr\hidewidth\smash{$-$}\hidewidth\crcr$\pitchfork$\crcr}
  }%
}
\makeatother

\def\s{\subseteq}
\def\forces{\Vdash}

\DeclareMathOperator{\otp}{otp}

\renewcommand{\mid}{\mathrel{|}\allowbreak}

\newcommand{\dom}{\mathop{\mathrm{dom}}\nolimits}

\newcommand{\cof}{{\mathrm{cof}}}

\title[The failure of the Ultimate-$L$ conjecture]{The failure of the Ultimate-$L$ conjecture}

\author[Poveda]{Alejandro Poveda}
\address{Departamento de Matemáticas, CUNEF Universidad,  28040, Madrid,  Spain.}
\email{alejandro.poveda@cunef.edu}
\urladdr{https://www.alejandropovedaruzafa.com}


\usepackage{graphicx}

\begin{document}

\maketitle

\begin{abstract}
   We prove  \emph{Tower Sealing} from a supercompact cardinal and a proper class of Woodin cardinals. This implies that under Woodin's $V=\mathrm{Ultimate}$-$L$  there are no supercompact cardinals. In particular, Woodin's $\mathrm{Ultimate}$-$L$ conjecture fails. This constitutes a major shift in paradigm in the foundations of mathematics. 
\end{abstract}

\section{Introduction}

The main result proved in this paper reads as follows:

\begin{MAIN}
 Suppose that there is a class of Woodin cardinals and a supercompact cardinal. Then Woodin's Tower Sealing principle holds. Consequently, the $\mathrm{Ultimate}$-$L$ conjecture is false.   
\end{MAIN}
The above solves Woodin's \emph{Sealing Problem}  (see e.g., \cite{SargMuller,GodelsProgram}) and implies a dramatic shift on the inner model program and the foundations of mathematics. It is unclear what the evolution of the  inner model program will be after our theorem.

\smallskip

\section{The  Main Technical Theorem}
Given a formula  $\varphi(x)$ and $\kappa$ an uncountable regular cardinal, denote by $\square^\kappa \, \varphi(a)$ the assertion that $\varphi(a)$ holds in every generic extension via a $\kappa$-directed-closed forcing. More pedantically, $\square^\kappa \, \varphi(a)$ stands for
$$\text{``For all $\kappa$-directed-closed poset $\mathbb{P}$, $\one\forces_{\mathbb{P}}\varphi(\check{a})$"}$$

Given a Woodin cardinal $\delta$ we respectively denote by $\mathbb{P}_{<\delta}$ and $\mathbb{Q}_{<\delta}$ the full and countable towers based on the cardinal $\delta$ (see \cite{LarsonTower}).

\smallskip

The main technical theorem from which our \textbf{Main Theorem} follows is:

\begin{theorem}\label{thm:Magidorsconjectureisfalse}   Suppose  $\delta$ is a supercompact cardinal, $\varphi(x)$  is a $\Pi_2$ formula and $\mathbb{P}\in\{\mathbb{P}_{<\delta}, \mathbb{Q}_{<\delta}\}$. Then, for each generic filter $J\s \mathbb{P}$ and $a\in M$,
$$\text{$M\models ``\square^{\omega_1}\,  \varphi(a)$"  $\Rightarrow$ $V[J]\models \varphi(a)$}.$$
Moreover, if $\mathbb{P}=\mathbb{P}_{<\delta}$ then 
$\text{$``M\models \square^\delta\,  \varphi(a)$  $\Rightarrow$ $V[J]\models \varphi(a)$"}$.
\end{theorem}
Our \textbf{Main Theorem} will be a corollary of Theorem~\ref{thm:Magidorsconjectureisfalse}. In fact, Theorem~\ref{thm:Magidorsconjectureisfalse} has many other striking consequences. For instance, it settles in the negative the failure of Magidor's longstanding conjecture on changing cofinalities above a supercompact cardinal or Moore's conjecture on models of $\mathrm{MRP}$ (\cite[Conjecture 5.1]{MoorePrikry}). We believe that many more applications of Theorem~\ref{thm:Magidorsconjectureisfalse} are to come.

\smallskip

A key technical innovation introduced by Theorem~\ref{thm:Magidorsconjectureisfalse} is Lemma~\ref{lemma: key ultrapower}, which implies that (fragments of) generic extensions by the stationary tower can be recasted as (fragments of) generic extensions by sufficiently closed\footnote{By $\omega_1$-directed-closed forcing if $\mathbb{P}:=\mathbb{Q}_{<\delta}$ and $\delta$-directed-closed forcing if $\mathbb{P}:=\mathbb{P}_{<\delta}$.} forcing (see \eqref{eq:diamond}). Similar ideas have been used in  the study of side condition forcing. For instance, in work of De Bondt––Velickovic \cite{BenBoban} to show that the existence of projectively stationarily many countable generic substructures implies that $\mathrm{NS}_{\omega_1}$ is precipituous. The version of Lemma~\ref{lemma: key ultrapower} presented here is due to the author and was discovered independently.

\subsection{The idea}\label{sec: the idea} Suppose the theorem were  false. Then, there are  offending $\Pi_2$ formulas $\varphi(x)$, generics $J\s \mathbb{P}$ and sets $a\in M$. Let $p\in J$ be such that 
\begin{equation}\label{eq:beginning}  p\forces_{\mathbb{P}}\neg \varphi(\tau_a), 
\end{equation}
where $\tau_a$ is a $\mathbb{P}$-name such that $\one\forces \pi([f]_{\dot{J}})=\tau_a$ where $f\colon \dom(f)\to V$ is function with $\dom(f)\in \mathbb{P}$  such that $a_J=\pi([f]_J)$.\footnote{Here $\pi$ denotes the Mostowski collapse.} By strengthening $p$ in $J$ if necessary,  \L os theorem for the generic ultrapower $M\s V[J]$ gives us 
\begin{equation}\label{eq:Los}
  \{x\in \dom(f)\mid V\models \square^\delta \varphi(f(x))\}\in J.
\end{equation}

Without loss of generality, we assume that the above is  the domain of $f$.

\smallskip

Since $\varphi(x)$ is a $\Pi_2$ formula, the  expression in \eqref{eq:beginning} is a $\Sigma_2$ formula with parameters $p, \mathbb{P}$ and $\tau_a$. Letting $\lambda>\delta$ with $V_\lambda\prec_{\Sigma_2} V$ we have
$$V_\lambda\models ``p\forces_{\mathbb{P}}\neg \varphi(\tau_a)".$$
Let $\Theta>\lambda^{++}+\omega $ be a big enough regular cardinal such that 
$$V_\Theta\models ``\text{$V_\lambda\models p\forces_{\mathbb{P}}\neg \varphi(\tau_a)$}".$$
The idea is the following. Suppose that $\mathcal{X}\prec V_\Theta$ contains all parameters relevant to the discussion (including $p,\mathbb{P}, a,\tau_a, f$, etc).\footnote{In our concrete situation, $\mathcal{X}$ will be added by a $\omega_1$-directed-closed forcing. It will be the intersection with $V_\Theta$ of a bigger self-generic structure added by this same poset poset.} Let $\overline{\mathcal{X}}$ denote the Mostowski collapse of $\mathcal{X}$. We want to realize  generic  extensions of  $\overline{\mathcal{X}}$ by the local Woodin tower $\mathbb{P}^{\overline{\mathcal{X}}}$ by way of a generic extension of $V$ via a  $\omega_1$-directed-closed (resp. $\delta$-directed-closed)  forcing, called ${\mathbb{X}_*}$.  Concretely, this latter poset  is going to add an elementary structure $\mathcal{X}_*$ that is self-generic for $\mathbb{P}$. This structure will automatically induce a  $\mathbb{P}^{\overline{\mathcal{X}}}$-generic filter over $\overline{\mathcal{X}}$:
$$G=\{a\in \mathbb{P}^{\overline {\mathcal{X}}}\mid {\mathcal{X}_*}\cap \bigcup \sigma(a)\in \sigma(a) \},$$
being
$\sigma\colon\overline{\mathcal{X}}\to \mathcal{X}$ the inverse of the Mostowski collapse map $\pi\colon \mathcal{X}\to \overline{\mathcal{X}}$.

\smallskip

Given a $V$-generic filter  $H\s {\mathbb{X}_*}$, we will arrange that its induced self-generic  structure $\mathcal{X}_*$   captures the  condition $p\in \mathbb{P}$.\footnote{This is standard terminology. It means that $\mathcal{X}_*\cap \bigcup p\in p$.} Then, we will form the $\overline{\mathcal{X}}$-generic filter $G$ and finally we shall prove the following key equality:
\begin{equation}\label{eq:diamond}
\tag{$\Upsilon$} \overline{\mathcal{X}}[G]_{\overline{\lambda^{++}}}=V[H]_{\overline{\lambda^{++}}}   
\end{equation}
The proof of equality \eqref{eq:diamond} uses ––in a rather genuine way–– the supercompactness of $\delta$. Concretely, \eqref{eq:diamond} is based on two key lemmas: (1) A covering lemma (see Lemma~\ref{lemma:covering}); and (2) an analysis of generic ultrapowers via $G$ inside the model $\mathcal{\overline{X}}[G]$  (see Lemma~\ref{lemma: key ultrapower})

\smallskip

Assuming \eqref{eq:diamond}, one arrives at an immediate contradiction with our original assumption. Indeed, first of all, by elementarity of $\mathcal{X}$ in $V_\Theta$, we have
$$\mathcal{X}\models ``\text{$V_{\lambda}\models {p}\forces_{\mathbb{P}}\neg \varphi(\tau_a)"$},$$
and the same formula holds  true in $\overline{\mathcal{X}}$ relative to the collapsed parameters (i.e., $\bar p, \bar\delta,\bar\lambda, \bar\tau_a$, $\bar f$).\footnote{In our construction we shall ensure that $\bar{\delta}=\delta$ and $\bar{p}\in G$.} Combining this with $\bar p\in G$\footnote{Indeed, $\bar p\in G$ because $\sigma(\bar p)=p$ is captured by $\mathcal{X}_*$.} we will have that 
$$\overline{\mathcal{X}}[G]_{\bar\lambda}\models \neg \varphi((\bar{\tau}_a)_G).\footnote{Note that $\overline{\mathcal{X}}[G]_{\bar\lambda}=\overline{\mathcal{X}}_{\bar\lambda}[G]$ as the tower $\mathbb{P}^{\overline{\mathcal{X}}}$ is based on $\bar\delta$, whereas $\bar\lambda$ is (in $\overline{\mathcal{X}}$) a Beth fixed point above $\bar\delta$.}$$
Our construction will also ensure that $V\models \square^\delta \varphi((\bar{\tau}_a)_G)$ holds.

To show this, first, by elementarity, the trivial condition on ${\mathbb{P}}^{\overline{\mathcal{X}}}$ forces $``\bar{\tau}_a=\pi([\bar{f}]_{\dot{J}})$" ergo,
$(\bar{\tau}_a)_G=\pi([\bar{f}]_G)$. Second, by  our  forthcoming Lemma~\ref{lemma: key ultrapower}, if $\mathrm{Ult}(\mathrm{trcl}(\{\bar{\tau}_a\}),G)$ is the generic ultrapower and  
    $$
\begin{tikzcd}
    (\mathrm{trcl}(\{\bar{\tau}_a\}),\in)\arrow[r, "{\sigma}"] \arrow[d, "j_G"'] 
     & (\mathrm{trcl}(\{{\tau}_a\}),\in)  \\
  ( \mathrm{Ult}(\mathrm{trcl}(\{\bar{\tau}_a\}),G),\in_G) \arrow[ru, "{k_G}"'] & 
\end{tikzcd}
$$
is the usual diagram of elementary embeddings, then the map
$$k_G([g]_G):=\sigma(g)(\sigma``\bigcup \dom(g))$$
is the mostowski collapse (see the proof of Lemma~\ref{lemma: key ultrapower}). 

\smallskip

As such,
$(\bar{\tau}_a)_G=k_G([\bar{f}]_G)=\sigma(\bar{f})(\sigma``\bigcup \dom(\bar{f}))=f(\sigma``\bigcup \dom(\bar{f}))$.

\smallskip

Therefore, setting $b=f(\sigma``\bigcup \dom(\bar{f}))$, \eqref{eq:diamond} yields
$$\overline{\mathcal{X}}[G]_{\bar\lambda}=V[H]_{\bar{\lambda}}\models \neg \varphi(b).$$
By elementarity, $\bar\lambda$ is a $\Sigma_1$-correct cardinal
 (i.e., $\beth_{\bar{\lambda}}=\bar{\lambda}$)  in $\overline{\mathcal{X}}$ ergo it remains so in $\overline{\mathcal{X}}[G]_{\overline{\lambda^{++}}}=V[H]_{\overline{\lambda^{++}}}$, and thus in $V[H]$ as well.  Therefore 
$$V[H]_{\bar{\lambda}}\models \neg \varphi(b)\; \Rightarrow\; V[H]\models \neg \varphi(b),$$
and $\neg \varphi(x)$ is $\Sigma_2$. However,
 $V[H]\models \varphi(b)$ holds because $V\models \square_{\omega_1} \varphi(b)$ (resp. $V\models \square^\delta \varphi(b)$) holds and $H$ is generic for a $\omega_1$-directed (resp. $\delta$-directed-closed) forcing. We have reached a contradiction.
\begin{remark}
    It is worth emphasizing that at no point  we have forced with the tower $\mathbb{P}$. Instead, we have arrived at a contradiction  after forcing with its local version $\mathbb{P}^{\overline{\mathcal{X}}}$ and with the $\delta$-directed-closed forcing ${\mathbb{X}_*}$.
\end{remark}

\subsection{The proof}
Suppose  the theorem is false. Let $\varphi(x)$, $J\s \mathbb{P}$ and $a\in M$ offending objects. Fix $p\in J$ such that
  $p\forces_{\mathbb{P}}\neg \varphi(a)$. Let $f\colon \dom(f)\to V$ be a function representing $a$; namely, $\pi([f])_J=a$. Our proof will show how to arrange the scenario described in \S\ref{sec: the idea}. After that, the theorem will follow from the argument given before.
\begin{notation}
We are going to fix
a global well-ordering of the universe $\lhd$ and a $\delta$-complete fine normal ultrafilter $\mathcal{U}$ on $\mathcal{P}_\delta(V_\Theta)$. In addition, we shall consider the following two algebras in the expanded language of set theory:
\begin{itemize}
    \item $\mathcal{A}_*=(V_{\lambda^{++}+\omega}, \in,\lhd, \kappa,\delta, \lambda, p, \mathbb{P},f)$.
    \item $\mathcal{A}^*=(V_{\Theta+\omega},\in, \lhd, {\mathcal{A}_*}, \kappa,\delta,\lambda, p, \mathbb{P}, \Theta, \mathcal{P}_\delta(V_\Theta), \mathcal{U},f).$
\end{itemize}
Given an extensional well-founded structure $X$, we  denote by $\pi\colon X \to \overline{X}$ its Mostowski collapse isomorphism and by $\sigma$ the inverse isomorphism. The convention will be that objects with bars (such as $\bar{x}$) denote the collapse of the correspoding object (i.e., $x$).
\end{notation}
Let us describe the forcing ${\mathbb{X}^*}$ adding a self-generic structure for  $\mathbb{P}$.

\begin{definition}

    Let $\mathbb{X}(\mathcal{A}^*)$ be the poset consisting of  elementary submodels $X\prec \mathcal{A}^*$ with cardinality less than $\delta$, if $\mathbb{P}=\mathbb{P}_{<\delta}$, or countable if $\mathbb{P}=\mathbb{Q}_{<\delta}$.  For a model $X\in\mathbb{X}(\mathcal{A}^*)$ we write $$\delta_X:=\sup(X\cap \delta).$$
    
    Given models $X, Y\in \mathbb{X}(\mathcal{A}^*)$  write $Y\leq X$ whenever $Y$ \emph{end-extends} $X$; more formally, $Y\leq X$ if $X\s Y$ and $X\cap V_{\delta(X)}=Y\cap V_{\delta(X)}$.

    \smallskip

    The poset $\mathbb{X}({\mathcal{A}_*})$ is defined in a completely analogous way.
\end{definition}
\begin{notation}
    To simplify notations we shall write $$\text{${\mathbb{X}^*}:=\mathbb{X}(\mathcal{A}^*)$ and ${\mathbb{X}_*}:=\mathbb{X}({\mathcal{A}_*})$.}$$
\end{notation}
For later use we prove the following easy lemma:
\begin{lemma}\label{lemma:projection}
   $\Pi\colon {\mathbb{X}^*}\to {\mathbb{X}_*}$ given by $X\mapsto X\cap V_{\lambda^{++}+\omega}$ is a projection.
\end{lemma}
\begin{proof}
Clearly, $\Pi$ is order-preserving. Let $X\in {\mathbb{X}^*}$ and $Y\in {\mathbb{X}_*}$ be such that $Y\leq X\cap V_{\lambda^{++}+\omega}$. Let us consider the structure $$X':=\mathrm{Hull}^{\mathcal{A}^*}(X\cup Y).$$

\begin{claim}
    $X'\cap V_{\lambda^{++}+\omega}=Y$.
\end{claim}
\begin{proof}[Proof of claim]
  The right-to-left inclusion is clear. For the other inclusion let
$t^{\mathcal{A}^*}(\vec x,\vec y)\in V_{\lambda^{++}+\omega}$, where $\vec x\in X^{<\omega}$ and
$\vec y\in Y^{<\omega}$. Let $n<\omega$ be big enough so that
$\vec y$ and $t^{\mathcal{A}^*}(\vec x,\vec y)$ belong to $V_{\lambda^{++}+n}$.
Consider the function
$$
   g:(V_{\lambda^{++}+n})^{|\vec y|}\longrightarrow V_{\lambda^{++}+n}
$$
given by $g(\vec u):=t^{\mathcal{A}^*}(\vec x,\vec u)$ whenever this value belongs
to $V_{\lambda^{++}+n}$, and $\varnothing$ otherwise. Since $g$ is
definable in ${\mathcal{A}^*}$ from $\vec x,\lambda$ and $n$, $g\in X$. Clearly, 
$g\in V_{\lambda^{++}+\omega}$, ergo $g\in X\cap V_{\lambda^{++}+\omega}\subseteq Y$. Since $Y\prec \mathcal{A}_*$ it follows that 
$t^{\mathcal{A}^*}(\vec x,\vec y)=g(\vec y)\in Y$.
\end{proof}

\begin{claim}
    $X'\leq X$.
\end{claim}
\begin{proof}[Proof of claim]
 By the previous claim and our assumption on $Y$,
$$
 X'\cap V_{\delta(X)}=Y\cap V_{\delta(X)}
                    =(X\cap V_{\lambda^{++}+\omega})\cap V_{\delta(X)}=X\cap V_{\delta(X)}.
$$
Clearly $X\subseteq X'$, so we are done.
\end{proof}
We are done with the proof of the lemma.
\end{proof}

Let $K\s {\mathbb{X}^*}$ be a generic  filter over $V$ and let $\mathcal{X}^*:=\bigcup K$. Obviously,
   $$\mathcal{X}^*\prec {\mathcal{A}^*}.$$
   Conveniently, we choose $K$ in advance so that it captures $p$; namely, we choose it so that $K$ contains a model $X\in K$ such that $ X$ captures $p$.\footnote{Such a $X$ always exists in that $p$ is stationary.} We shall also let $H\s {\mathbb{X}_*}$  the generic filter over $V$ induced by $\Pi``K$, and denote $\mathcal{X}_*:=\bigcup H$. Once again, it is obvious that
   $\mathcal{X}_*\prec \mathcal{A}_*$.

   \smallskip

   Let us now devote some effort to prove the main properties of ${\mathbb{X}^*}$. The analysis of the truncated poset ${\mathbb{X}_*}$ is completely analogous.
\begin{lemma}\label{lemma:closure}
${\mathbb{X}^*}$ is $\delta$-directed-closed (resp. $\omega_1$-directed-closed) if $\mathbb{P}=\mathbb{P}_{<\delta}$ (resp. $\mathbb{P}=\mathbb{Q}_{<\delta}$).
\end{lemma}
\begin{proof} Given a directed set of conditions $D\s {\mathbb{X}^*}$ of size less than $\delta$ (resp. countable), take $Y:=\bigcup D$. Clearly, $Y\prec {\mathcal{A}^*}$ and has size less than $\delta$ (resp. is countable). We claim that $Y:=\bigcup D$ is a lower bound for every $X\in D$. For this, it is enough to check that $Y\cap V_{\delta(X)}=X\cap V_{\delta(X)}$. Let $x\in Y\cap V_{\delta(X)}$. Then $x\in Z$ for some $Z\in D$. By
directedness of $D$, there is $W\in D$ with $W\leq X$ and $W\leq Z$. Since $W\leq Z$, we have $x\in Z\cap W$. Thus, as $W\leq X$, $x\in Z\cap V_{\delta(X)}=X\cap V_{\delta(X)}$. Therefore $x\in X$.
This shows $Y\cap V_{\delta(X)}\subseteq X\cap V_{\delta(X)}$. The converse
is immediate from $X\subseteq Y$.
\end{proof}
In order to secure the self-genericity of $\mathcal{X}^*$ with respect to $\mathbb{P}$ we need to prove a ``capturing antichains'' lemma. Its proof is rather standard and it exploits the fact that $\delta$ is a  $2^\delta$-supercompact cardinal.
\begin{lemma}[Capturing]\label{lemma:capturing}
 If $X\in {\mathbb{X}^*}$, $A\s \mathbb{P}$ is a maximal antichain and  $A\in X$,  there is $Y\in \mathbb{X}$ such that $Y\leq X$ and $Y$ captures $A$.
\end{lemma}
\begin{proof}
The proof is based on Woodin's  analysis of semi-properness of predense sets $D\s \mathbb{P}$, which is excellently explained by Larson in \cite{LarsonTower}. We
spell out the details for the case where $\mathbb{P}=\mathbb{P}_{<\delta}$ as the case where $\mathbb{P}$ is the countable tower $\mathbb{Q}_{<\delta}$ is completely analogous, taking countable models.

\smallskip

Let us say that $M\prec V_{\delta+1}$ is \emph{good} if there is $N\prec V_{\delta+1}$ such that $M\s N$, $M\cap V_{\delta(M)}=N\cap V_{\delta(N)}$ and $N$ captures $A$. If $M$ is not good then it is bad.
\begin{claim}
    $\{M\prec V_{\delta+1}\mid \text{$M$ is good}\}$ is a club in $\mathcal{P}(V_{\delta+1})$.
\end{claim}
\begin{proof}[Proof of claim]
The proof of this claim is the same as the one given by Larson in  \cite[Theorem~2.5.17]{LarsonTower}. We provide the details, for the full tower $\mathbb{P}_{<\delta}$,  for completeness. The argument for $\mathbb{Q}_{<\delta}$ is completely analogue.

\smallskip

Assume that $a:=\{M\prec V_{\delta+1}\mid \text{$M$ is bad}\}$ is stationary. Let $k\colon V\to \hat{M}$ be an elementary embedding witnessing the $2^\delta$-supercompactness of $\delta$. Then, $a\in k(\mathbb{P}_{<\delta})$. By maximality, there is $b\in k(A)$ that is compatible with $a$; say, the condition witnessing this is  $c\in k(\mathbb{P}_{<\delta})$. 

Since $c$ is stationary, there is  $N\prec V_{\chi}^{\hat{M}}$ (for some large $\chi$) such that $$\text{$N\cap \bigcup c\in c$, $\{k\restriction V_{\delta+1}, a,b\}\s N$.}$$  In particular, as $c\leq a, b$, we get the following properties:
\begin{itemize}
    \item $N\cap \bigcup b\in b$ (i.e., $N$ captures $b$);
    \item $M:=N\cap\bigcup a= N\cap  V_{\delta+1}\in a$ (i.e., $M$ is bad).
\end{itemize}
 By elementarity, $k(M)=k``M$ is bad in $M$. We claim, however,  that $k``M$ must be good, as witnessed by its end-extension $N':=N\cap k(V_{\delta+1})$.

\smallskip

First,  $N'$ captures $b\in k(A)$ as  $N$ captures $b$ and  $b\in k(\mathbb{P}_{<\delta})\s  k(V_{\delta+1})$. Second, $M\s N$ and $k\restriction V_{\delta+1}\in N'$, ergo $k``M \s N'$. Third, we claim that 
$$N'\cap (V_{\delta_{k(M)}})^{\hat{M}}=k(M)\cap (V_{\delta_{k(M)}})^{\hat{M}}.$$
To show this, first observe that $\delta_{k(M)}=k(\sup(M\cap \delta))=\delta(M)<\delta$. Since actually $N'\cap V_{\delta}=k(M)\cap V_{\delta}$, the above-displayed equation is  true. We therefore conclude that $N'$ witnesses the goodness (in $\hat{M}$) of $k(M)$.
\end{proof}
Now we lift goodness  to substructures of ${\mathcal{A}^*}$.

\smallskip

Let $X\in {\mathbb{X}^*}$ be such that $A\in X$. Since $X\prec {\mathcal{A}^*}$, $\delta\in X$ hence $V_{\delta+1}\in X$ (as $V_{\delta+1}$ is definable in ${\mathcal{A}^*}$ from $\delta$). Easily,   $X\cap V_{\delta+1}\prec V_{\delta+1}$.

Now, since  $C:=\{M\prec V_{\delta+1}\mid \text{$M$ is good}\}$ is a club in $\mathcal{P}(V_{\delta+1})$ there is $$F\colon [V_{\delta+1}]^{<\omega}\to V_{\delta+1}$$ whose set of closure points $C(F):=\{x\s  V_{\delta+1}\mid F``[x]^{<\omega}\s x \}$ are all contained in $C$. All of this takes place in ${\mathcal{A}^*}$ and $C\in X$ (goodness is a definable property), ergo, by elementarity of $X$, there is such a function $F\in X$ such that $C(F)\s C$. Once again, by elementarity,  $X\cap V_{\delta+1}$ is closed under $F$, ergo $X\cap V_{\delta+1}$ is good. We thus find $N\prec V_{\delta+1}$ such that $X\cap V_{\delta+1}\s N$,   $X\cap V_{\delta(X)}= N\cap V_{\delta(X)}$, capturing the maximal antichain $A$.

\smallskip

Let $Y:=\mathrm{Hull}^{{\mathcal{A}^*}}(X\cup (N\cap V_\delta))$. The following claim is standard:
\begin{claim}
\begin{equation}\label{eq:star}
\tag{*} Y\cap V_\delta = N\cap V_\delta,   
\end{equation}   
\end{claim}
\begin{proof}[Proof of claim]
   The right-to-left inclusion of \eqref{eq:star} is clear. For the opposite, let $t^{{\mathcal{A}^*}}(\vec{x},\vec{y})$ be a Skolem term in $Y\cap V_\delta$ with $\vec{x}\in X^{<\omega}$ and $\vec{y}\in (N\cap V_\delta)^{<\omega}$. Consider the function $f\colon V_{\delta}^{|\vec{y}|}\to V_\delta$ given by $f(u):=t^{{\mathcal{A}^*}}(\vec{x},u)$, provided this value is in $V_\delta$ (otherwise we set it to be $\emptyset$). Since $f$ is definable in ${\mathcal{A}^*}$ from $\vec{x}\in X^{<\omega}$ it follows that $f\in X$. Therefore, $f\in X\cap V_{\delta+1}\s N$ by our choice of $N$. But $N\prec V_{\delta+1}$ and $\vec{y}\in N$, ergo $t^{{\mathcal{A}^*}}(\vec{x}, \vec{y})=f(\vec{y})\in  N$. This means that $f(\vec{y})\in N\cap V_\delta$, as needed. 
\end{proof}
The above yields  $Y\cap V_{\delta(X)}=X\cap V_{\delta(X)}$, and clearly $Y$ captures $A$.
\end{proof}
We obtain the following immediate corollary:
\begin{cor}
    $\mathcal{X}^*$ is a self-generic structure for $\mathbb{P}$.
\end{cor}
\begin{proof}
    Let $A\in \mathcal{X}^*$ be a maximal antichain for $\mathbb{P}$. Let $X\in K$ be such that $A\in X$. Applying Lemma~\ref{lemma:capturing}, there is  $Y\leq X$ such that $Y$ captures $A$. In fact,  by genericity,  we can assume that $Y\in K$. Ergo, the bigger structure $\mathcal{X}^*$ captures the antichain $A$ as well.
\end{proof}
\begin{notation}
    We shall denote $\mathcal{X}:=\mathcal{X}^*\cap V_\Theta$. Note that since $\mathcal{X}^*\prec {\mathcal{A}^*}$, $\Theta\in \mathcal{X}$, and so it follows that $V_\Theta\in \mathcal{X}$. As a result, $\mathcal{X}\prec V_\Theta$.
\end{notation}
\begin{remark}\label{remark: X}
  $\mathcal{X}$ contains all the  parameters mentioned in the smaller algebra ${\mathcal{A}_*}$ (i.e., $p,\kappa,\delta, \lambda,f$, etc). Since, by assumption, the condition $p$ was captured by $\mathcal{X}^*$, the smaller substructure  $\mathcal{X}_*=\mathcal{X}\cap V_{\lambda^{++}+\omega}$ also captures $p$.
\end{remark}
The crux of the matter is establishing the key equality given by  \eqref{eq:diamond}.

 The way we do it is by ensuring two properties; namely:
 \begin{enumerate}
     \item $V_\Theta\s \overline{\mathcal{X}}[G]$; 
     \item $H\in \overline{\mathcal{X}}[G]$.
 \end{enumerate}
 $G$ is the $\mathbb{P}^{\overline{\mathcal{X}}}$-generic induced by the self-generic structure $\mathcal{X}_*$ (see Lemma~\ref{lemma:generic}).

\smallskip
 
 Clause~(2) will follow from the fact that $H$ is recoverable from $\mathcal{X}_*$ and  $\mathcal{X}_*=\mathcal{X}\cap {\mathcal{A}_*}$. Clause~(1) will be ensured by the following covering lemma which, to the best of our knowledge, is new in the context of the study of the stationary tower.
\begin{lemma}[Covering]\label{lemma:covering}
    For each $x\in V_\Theta$ the following set is dense open:
    $$D_x:=\{X\in {\mathbb{X}^*}\mid \exists y\in X\cap \mathcal{P}_\delta(V_\Theta)\,(x\in y)\}.$$ 
\end{lemma}
\begin{proof}
   Opennes is clear. For density, fix $X\in {\mathbb{X}^*}$. For each $y\in \mathcal{P}_\delta(V_\Theta)$ let
   $$X_y:=\mathrm{Hull}^{{\mathcal{A}^*}}(X\cup \{y\}).$$
   We claim that $\{y\in \mathcal{P}_\delta(V_\Theta)\mid X_y\leq X\}\in \mathcal{U}$.\footnote{Recall that $\mathcal{U}$ was a $\delta$-complete fine normal ultrafilter on $\mathcal{P}_\delta(V_\Theta)$.} In particular, any $y$ in this set will yield a condition $X_y$ extending $X$. By fineness, for $\mathcal{U}$-many $y\in \mathcal{P}_\delta(V_\Theta)$ we will have that $x\in y$. Thus, we will obtain $X_y\in D_x$.

   \smallskip

   Let $i\colon V\to M_{\mathcal{U}}$ denote the ultrapower by the fixed ultrafilter $\mathcal{U}$.

   \smallskip

   We need to check that $i(X)_{i``V_\Theta}\leq i(X)$. As before, $i(X)$ is simply $i``X$, which yields $\delta(i(X))=\delta(X)$. To complete the proof it suffices to check that
   $$\mathrm{Hull}^{i({\mathcal{A}^*})}(i``X\cup \{i``V_{\Theta}\})\cap V_{\delta}=i``X\cap V_{\delta}.$$
 The right-to-left inclusion is obvious. For the converse, let a Skolem term $t^{i({\mathcal{A}^*})}(i(\vec{x}), i``V_\Theta)$ in $V_\delta$. Then, $t^{i({\mathcal{A}^*})}(i(\vec{x}), i``V_\Theta)=y$
   for some $y\in V_\delta$. Hence, $$\{s\in \mathcal{P}_\delta(V_\Theta)\mid t^{{\mathcal{A}^*}}(\vec{x},s)=y\}\in \mathcal{U}.$$ Thus, $y$ is the unique member of $V_\delta$ such that $\{s\in \mathcal{P}_\delta(V_\Theta)\mid t^{{\mathcal{A}^*}}(\vec{x},s)=y\}$ is $ \mathcal{U}$-large. Hence, $y$ is definable in ${\mathcal{A}^*}$ from $\mathcal{U},\vec{x}$ and $V_\delta$ and $X\prec {\mathcal{A}^*}$ contains all those parameters. Therefore, $y\in X$ and thus, $y\in i``X\cap V_\delta$. 
\end{proof}
As an immediate corollary we deduce the following:
\begin{cor}\label{cor: X*unbounded}
    Both $\mathcal{X}^*\cap \delta$ and $\mathcal{X}\cap \delta$  are unbounded in $\delta$.
\end{cor}
\begin{proof}
Let $\alpha < \delta$. The previous lemma yields a  set $y\in \mathcal{X}^*$, in $\mathcal{P}_\delta(V_\Theta)$, such that $\alpha\in y$. Thus, $\alpha \leq  \sup(y\cap \delta)<\delta$ by regularity of $\delta$ in $V$. Since $y\cap \delta\in \mathcal{X}^*$ we conclude that $\sup(y\cap \delta)\in \mathcal{X}^*$.  
\end{proof}

 We need to do some computations with the Mostowski collapse:
\begin{lemma}\label{lemma:computation transitive collapse}
$\overline{\mathcal{X}_*}=(V_{\bar{\lambda}^{++}+\omega})^{\overline{\mathcal{X}}}$ and 
$$
\bar{\delta}=\begin{cases}
 \delta, & \text{if $\mathbb{P}=\mathbb{P}_{<\delta}$};\\
 \omega_1^V, & \text{if $\mathbb{P}=\mathbb{Q}_{<\delta}$}.
\end{cases}
$$
In particular, $\pi\restriction \mathcal{X}_*$ is the Mostowski collapse map of $\mathcal{X}_*$ and  its transitive collapse,  $\overline{\mathcal{X}_*}$, belongs to the collapse  $\overline{\mathcal{X}}$ of the parent model $\mathcal{X}$.
\end{lemma}
\begin{proof}
 If $\mathbb{P}=\mathbb{P}_{<\delta}$ then $\bar\delta=\delta$ because $\mathcal{X}^*\cap \delta=\mathcal{X}\cap \delta$ is unbounded in $\delta$. Otherwise, if  $\mathbb{P}=\mathbb{Q}_{<\delta}$, given $\alpha<\delta$, the proof of Corollary~\ref{cor: X*unbounded} enable us to take $Y\in K$
with $\delta(Y)>\alpha$. Then $\mathcal{X}^*\cap\alpha=Y\cap\alpha$ is countable.
Thus, every proper initial segment of $\mathcal{X}^*\cap\delta$ is countable. On
the other hand, $X\cap\delta$ is unbounded in $\delta$, hence it cannot
be countable since ${\mathbb{X}^*}$ does not add countable sequences of ordinals (see Lemma~\ref{lemma:closure}).
Therefore
$$
   \bar{\delta}=\mathrm{otp}(X\cap\delta)=\omega_1^{V[K]}=\omega_1^V.
$$
 
 Finally,   $V_{\lambda^{++}+\omega}$ is definable in $\mathcal{X}$ (all the parameters involved in this definition are in $\mathcal{X}$ and $\mathcal{X}\prec V_\Theta$) so, 
    by elementarity, $$\overline{\mathcal{X}}_*=\pi[\mathcal{X}_*]=\pi[\mathcal{X}\cap V_{\lambda^{++}+\omega}]=(V_{\overline{\lambda^{++}}+\omega})^{\overline{\mathcal{X}}}\in \overline{\mathcal{X}}.$$
    We are done with the lemma.
\end{proof}
Let $\overline{\mathbb{P}}$ be the Mostowski collapse of $\mathbb{P}$. This is nothing but the $\overline{\mathcal{X}}$-version ({equivalently, $\overline{\mathcal{X}_*}$-version}) of the tower forcing based on $\bar{\delta}$. Since $\mathcal{X}_*$ is self-generic for $\mathbb{P}$ it naturally induces an $\overline{\mathcal{X}_*}$-generic filter for $\overline{\mathbb{P}}$ via the inverse map $\sigma$. We get the following lemma, whose proof is standard:
\begin{lemma}\label{lemma:generic}
    $G=\{a\in \overline{\mathbb{P}}\mid  \sigma``(\bigcup a)\in \sigma(a)\}$ is generic over  $\overline{\mathcal{X}}$
\end{lemma}
\begin{proof}
Let us first establish an auxiliary claim:
\begin{claim}\label{claim: equality in the generic filter}
    $\mathcal{X}_*\cap \bigcup (\sigma(a))=\sigma``(\bigcup a)$ for all $a\in \overline{\mathbb{P}}.$
\end{claim}
\begin{proof}[Proof of claim]
By elementarity of $\sigma$, the above is equivalent to
$$\mathcal{X}_*\cap \sigma(\bigcup a)=\sigma``(\bigcup a).$$
Let $x$ be on the left-hand-side. Then $x=\sigma(\bar{x})$ for $\bar{x}\in \overline{\mathcal{X}_*}\cap \bigcup a$. Thus, $x\in \sigma``(\bigcup a)$. Suppose that $x$ is on the right-hand-side. Then $x=\sigma(\bar{x})$ with $\bar{x}\in \bigcup a$ which, by transitivity of $\overline{\mathcal{X}_*}$, is a member of $\overline{\mathcal{X}_*}$. Therefore we deduce that  $x\in \mathcal{X}_*\cap \sigma(\bigcup a),$
as needed.
\end{proof}
\begin{claim}
    $G$ is a filter.
\end{claim}
\begin{proof}[Proof of claim]
Let $a, b\in G$. To show that $a$ and $b$ are compatible we check that so are $\sigma(a)$ and $\sigma(b)$. To that end, set $Z=\bigcup \sigma(a)\cup \bigcup \sigma(b)$ and 
$$c:=\{z\s Z\mid z\cap \bigcup \sigma(a)\in \sigma(a)\,\wedge\, z\cap \bigcup \sigma(b)\in \sigma(b)\}.$$
We claim that $c$ is stationary.

\smallskip

Otherwise, there would be a function $F\colon [Z]^{<\omega}\to Z$ whose set of closure points avoids $c$. Since $c\in \mathcal{X}$, by elementarity, there is such an $F$ in $ \mathcal{X}$. Since $\mathcal{X}$ captures $\sigma(a)$ and $\sigma(b)$, it follows that $Z\cap \mathcal{X}\in c$, hence $$F``[Z\cap \mathcal{X}]^{<\omega}\s  Z\cap \mathcal{X},$$ yielding a contradiction with the non-stationarity of $c$.

\smallskip

To see that $G$ is upwards closed, suppose that $a\in G$ and
$a\leq b$ for some $b\in\overline{\mathbb{P}}$. By elementarity,
$\sigma(a)\leq\sigma(b)$. Thus, for every $x\in\sigma(a)$,
$x\cap\bigcup\sigma(b)\in\sigma(b)$. Since $a\in G$, we have
$\sigma``(\bigcup a)\in\sigma(a)$, hence
$$
\sigma``(\bigcup a)\cap\bigcup\sigma(b)\in\sigma(b).
$$
On the other hand, by elementarity of $\sigma$ and since
$\bigcup b\subseteq\bigcup a$,
$$
\sigma``(\bigcup a)\cap\bigcup\sigma(b)
=\sigma``(\bigcup a)\cap\sigma(\bigcup b)
=\sigma``(\bigcup b).
$$
Therefore, $\sigma``(\bigcup b)\in\sigma(b)$ and so $b\in G$,
as desired.
\end{proof}

\begin{claim}
    $G$ is generic over $\overline{\mathcal{X}}$
\end{claim}
\begin{proof}[Proof of claim]
    Let $A\in \overline{\mathcal{X}}$ be a maximal antichain for $\overline{\mathbb{P}}$. Then, $\sigma(A)\in \mathcal{X}$ is a maximal antichain for $\mathbb{P}$. However, $\sigma(A)\s V_{\delta}$ and $\mathcal{X}_*=X\cap V_{\lambda^{++}}$, ergo $\sigma(A)\in \mathcal{X}_*$. By self-genericity of the latter model, there is $b\in \mathcal{X}_*\cap A$ such that 
    $\mathcal{X}_*\cap \bigcup b\in b$. Note that since $\mathcal{X}_*=\sigma[\overline{\mathcal{X}_*}]$, there is $a\in \overline{\mathbb{P}}$ such that $b=\sigma(a)$. Applying Claim~\ref{claim: equality in the generic filter} we conclude that $\sigma``(\bigcup a)\in \sigma(a)$. 
\end{proof}
The above series of claims complete the proof.
\end{proof}
\begin{remark}
So, literally, $G$ is just the collection of all conditions $a\in \overline{\mathbb{P}}=\mathbb{P}^{\overline{\mathcal{X}_*}}$ such that $\sigma(a)$ is captured by $\mathcal{X}_*$. Thus, $\bar{p}\in G$ because $\mathcal{X}_*$ captures $p$.\footnote{Recall that $p\in \mathbb{P}$ was the condition fixed at the start of the proof.}
\end{remark}

 The end game of Theorem~\ref{thm:Magidorsconjectureisfalse} is the verification of property \eqref{eq:diamond}.

 \smallskip
 
 The following lemma is a  crucial innovation. To the best of our knowledge it has not been used in the study of the stationary tower. However, Velickovic has informed us that similar ideas have been used in  the study of side condition forcing. For instance, in work of de Bondt––Velickovic \cite{BenBoban} –– concretely in their proof of  $(c)\Rightarrow (d)$ in Proposition 4.4 –– a similar argument is carried out. The version presented here  is due to the author.

 \begin{lemma}\label{lemma: key ultrapower}
  Let $M\in \overline{\mathcal{X}}$ be a  transitive set. Then, the generic ultrapower $\mathrm{Ult}(M,G)$ is well-founded,  extensional and its transitive collapse satisfies  $$\overline{\mathrm{Ult}(M,G)}=\sigma(M).$$
 Consequently, 
$$\overline{\mathcal{X}}[G]_{\overline{\lambda^{++}}}=V[H]_{\overline{\lambda^{++}}}. 
$$ 
\end{lemma}
\begin{proof}
 Let $M\in \overline{\mathcal{X}}$ be transitive and consider the commuting diagram: 
    $$
\begin{tikzcd}
    (M,\in)\arrow[r, "{\sigma\restriction M}"] \arrow[d, "j_G"'] 
     & (\sigma(M),\in)  \\
  ( \mathrm{Ult}(M,G),\in_G) \arrow[ru, "{k_G}"'] & 
\end{tikzcd}
.$$
Here $\mathrm{Ult}(M,G)$ denotes the generic ultrapower of $M$ by $G$,\footnote{I.e., the generic ultrapower defined using functions $f\colon a\to M$ with $a\in \overline{\mathbb{P}}$ and $f\in \overline{\mathcal{X}}$.} $j_G$ is the associated generic elementary embedding and $k_G$ is the natural factor map:
$$k_G([f]_G):=\sigma(f)(\sigma``\bigcup \dom(f)).\footnote{This is well-defined whenever $\dom(f)\in G$ as in that case $\sigma``\bigcup \dom(f)\in\sigma(\dom(f))$.}$$

We will show that $k_G\colon (\mathrm{Ult}(M,G),\in_G)\to (\sigma(M),\in)$ is an isomorphism, in which case $\mathrm{Ult}(M,G)$ will be extensional and well-founded. 

Letting the Mostowski collapse $\pi\colon \mathrm{Ult}(M,G)\to \overline{\mathrm{Ult}(M,G)}$ we will form a commuting diagram taking $\iota=k_G\circ \sigma$ and we shall obtain
    $$
\begin{tikzcd}
     ( \mathrm{Ult}(M,G),\in_G)\arrow[r, "{k_G}"] \arrow[d, "\pi"'] 
     & (\sigma(M),\in) \\
 ( \overline{\mathrm{Ult}(M,G)},\in)\arrow[ru, "{\iota}" '] & 
\end{tikzcd}
.$$
Since $\iota$ is an isomorphism between transitive structures,  $\iota=\id$, and so  $$\text{$\overline{\mathrm{Ult}(M,G)}=\sigma(M)$ and $k_G=\pi$.}$$
From the above conclusion our ``in particular claim"  follows:
\begin{claim}
    $V_\Theta\s \overline{\mathcal{X}}[G]$ and $\sigma\restriction M, \sigma(M)\in \overline{\mathcal{X}}[G]$.
\end{claim}
\begin{proof}[Proof of claim]
It is clear that $\sigma\restriction M \in \overline{\mathcal{X}}[G]$ as this is obtained composing $j_G$ with the Mostowski collapse map. Similarly, $\sigma(M)\in \overline{\mathcal{X}}[G]$ as  $M, \sigma\restriction M\in \overline{\mathcal{X}}$.

For the last part, fix $x\in V_\Theta$. By our covering lemma (i.e., Lemma~\ref{lemma:covering}) there is a covering set $y\in \mathcal{P}_\delta(V_\Theta)\cap \mathcal{X}$ such that $x\in y$. Then take as a transitive set $M:=\mathrm{trcl}(\{\bar{y}\})\in \overline{\mathcal{X}}$ and apply the previously established fact to conclude that $\sigma(M)=\mathrm{trcl}(\{y\})\in \overline{\mathcal{X}}[G]$. Ergo, $x\in \overline{\mathcal{X}}[G]$, as needed.
\end{proof}
So, the whole proof boils down to the following claim:
\begin{claim}
   $k_G\colon (\mathrm{Ult}(M,G),\in_G)\to (\sigma(M),\in)$ is an isomorphism. 
\end{claim}
\begin{proof}[Proof of claim]
Certainly, $k_G$ is elementary (hence, injective) by the choice of $G$. It suffices to check that $k_G$ is surjective. Throughout, fix $x\in \sigma(M)$. 

\smallskip

Now we distinguish two cases: either $\overline{\mathbb{P}}$ is the full or  the countable tower.\footnote{Observe that if $\mathbb{P}:=\mathbb{P}_{<\delta}$ then $\overline{\mathbb{P}}=(\mathbb{P}_{<\delta})^{\overline{\mathcal{X}}}$. Otherwise, if $\mathbb{P}:=\mathbb{Q}_{<\delta}$, $\overline{\mathbb{P}}=(\mathbb{Q}_{<\omega_1^V})^{\overline{\mathcal{X}}}$. These are secured by Lemma~\ref{lemma:computation transitive collapse}.}

\smallskip

\textbf{Case $``\overline{\mathbb{P}}$ is the full tower":} By Lemma~\ref{lemma:covering}, there is $y\in \mathcal{P}_\delta(V_\Theta)\cap \mathcal{X}$ such that $x\in y$. Working in $\mathcal{X}$, let $f\colon \eta\to y$ be an enumeration of $y$ with $\eta<\delta$. Let $\xi<\eta$ be such that $f(\xi)=x$. Since $y\in \mathcal{X}$ we can assume that $y\s \sigma(M)$, and so that  $\bar{y}\s M$.  

\smallskip

Back in $\overline{\mathcal{X}}$, let $g\colon \mathcal{P}^{\overline{\mathcal{X}}}(\xi)\to \bar{y}$ be defined as $$g\colon z\mapsto \bar{f}(\otp(z\cap \xi))$$ whenever $\otp(z\cap \xi)<\bar{\eta}$; otherwise set any default value for this function. 

Notice two things: First, $g$ is the kind of functions for which we define $\mathrm{Ult}(M,G)$. Second, $\mathcal{P}^{\overline{\mathcal{X}}}(\xi)\in G$.\footnote{Indeed, $\mathcal{P}^{\overline{\mathcal{X}}}(\xi)\in G$ is the same as $\sigma``\xi\in \sigma(\mathcal{P}^{\overline{\mathcal{X}}}(\xi))=\mathcal{P}^{\mathcal{X}}(\sigma(\xi)).$} Hence, we can compute $k_G([g]_G)$:
$$k_G([g]_G)=\sigma(g)(\sigma``\bigcup \dom(g))=f(\otp(\sigma``\xi \cap \sigma(\xi)))=f(\otp(\sigma``\xi))=x.$$
Therefore, $k_G$ is surjective. 

\smallskip

\textbf{Case $``\overline{\mathbb{P}}$ is the countable tower":} The issue is that this time $\bar{\delta}=\omega_1^V$ (see Lemma~\ref{lemma:computation transitive collapse}) and $\xi$
can be any ordinal below $\eta <\delta$. In particular, the function
$z\mapsto\otp(z)$ on countable sets will be of no use if $\xi\ge\omega_1^V$.

\smallskip

Let us go back to $V$. Given $x\in V_\Theta$ we denote by $E_{x}$ the
set of all models $Z\in\mathbb{X}^*$ for which there is a $5$-tuple $\langle z,g,\zeta,\mu,\vec S\rangle \in Z$ such that:
\begin{enumerate}
\item $x\in z\in\mathcal{P}_\delta(V_\Theta)\cap Z$ and $g\colon\zeta \to z$ is a
bijection with $\zeta<\delta$.
\item $\mu\in(\zeta,\delta(Z))$ is a measurable cardinal and
$\vec S=\langle S_i\mid i<\zeta\rangle$ are disjoint stationary subsets of 
$\mu\cap\cof(\omega)$.
\item $\sup(Z\cap\mu)\in S_{g^{-1}(x)}$.
\end{enumerate}

\begin{subclaim}
 $E_x$ is dense in $\mathbb{X}^*$.   
\end{subclaim}
\begin{proof}[Proof of subclaim]

Let $Y\in\mathbb{X}^*$. Appealing to our covering lemma
(i.e., Lemma~\ref{lemma:covering}) and extending $Y$ if
necessary, we may assume that there is
$z\in Y\cap\mathcal P_\delta(V_\Theta)$ such that $x\in z$.
By elementarity of $Y$, there are $\zeta<\delta$ and
$g\colon \zeta\to z$ in $Y$ such that $g$ is a bijection.
Thus, $z,g,\zeta$ fulfill Clause~(1).

\smallskip

Let $\xi<\zeta$ be the unique ordinal such that $g(\xi)=x$.
Notice that we are not assuming that $\xi\in Y$.

\smallskip

Appeal again to  Lemma~\ref{lemma:covering}, 
to find  $Y'\leq Y$ with $\delta(Y')\in (\delta(Y),\delta)$.
Inside $Y'$ choose a measurable cardinal $\mu$ in $(\max\{\delta(Y),\eta\}, \delta(Y'))$, a  $\mu$-complete ultrafilter $\mathcal W$ on $\mu$
and a sequence $\vec{S}=\langle S_\alpha\mid \alpha <\eta\rangle$ of stationary subsets of $\mu\cap \cof(\omega)$ as in Clause~(2). Such an ultrafilter $\mathcal{W}$ exists in $Y$  because $Y\prec {\mathcal{A}^*}$ and $\delta$ is seen to be as a limit of measurables in $\mathcal{A}^*$. 

\smallskip

The goal is to show that there is $Z\in E_x$ extending $Y$. To that end, we  construe a continuous increasing sequence
$\langle M_i\mid i<\mu\rangle$ of elementary submodels of $\mathcal{A}^*$, with size less than $\mu$, as follows:\footnote{Let us remark that these models $M_i$ are not meant to be conditions in $\mathbb{X}$.} Set $M_0:=Y'$. At successor stages we use the $\mu$-completedness of $\mathcal{W}$ to choose an ordinal    $\zeta_i\in\bigcap(\mathcal{W}\cap M_i)$ with $
 \zeta_i>\sup(M_i\cap\mu)$. After that we set $$
 M_{i+1}:=\mathrm{Hull}^{\mathcal{A}^*}(M_i\cup\{\zeta_i\}).
$$
 We claim that for each $i<\mu$,
\begin{equation*}\tag{$\dagger$}\label{chain}
                  M_i\cap V_{\delta(Y)}=Y\cap V_{\delta(Y)}.
\end{equation*}

\smallskip

Let us prove this by induction on $i<\mu$:
For $i=0$ and limit stages \eqref{chain} is obvious.
Suppose that $t^{\mathcal{A}^*}(\vec u,\zeta_i)\in V_{\delta(Y)}$ with
$\vec u\in M_i^{<\omega}$. Choose $\alpha\in Y\cap\delta$ such that
$t^{\mathcal{A}^*}(\vec u,\zeta_i)$ belongs to $V_\alpha$. Let $g\colon \mu\to V_\alpha$ be given
by $g(\zeta):=t^{\mathcal{A}^*}(\vec u,\zeta)$ when the latter belongs to
$V_\alpha$, and $\varnothing$ otherwise. Then $g\in M_i$ because this is definable in ${\mathcal{A}^*}$ via $\vec{u}\in M_i$.
Since $\alpha<\delta(Y)<\mu$, $|V_\alpha|<\mu$ and $\mathcal{W}$ is $\mu$-complete, so there is a unique $w\in V_\alpha$ such
that $g^{-1}[\{w\}]\in\mathcal{W}$. By elementarity of $M_i$, both of $w$ and
$g^{-1}[\{w\}]$ belong to $M_i$, ergo $\zeta_i\in g^{-1}[\{w\}]$ by our choice. Thus $t^{\mathcal{A}^*}(\vec u,\zeta_i)=w\in M_i$,
as needed.

\smallskip

Now, $\langle\sup(M_i\cap\mu)\mid i<\mu\rangle$ is strictly increasing
and continuous. By stationarity of $S_\xi$, there is $i<\mu$
such that $\sup(M_i\cap\mu)\in S_\xi$.\footnote{Recall that $\xi<\eta$ was the ordinal such that $g(\xi)=x$.} Since this supremum has
cofinality $\omega$ we can take a countable cofinal set $a\subseteq M_i\cap\mu$. 

\smallskip

Finally, put
$$
Z:=\mathrm{Hull}^{\mathcal{A}^*}(Y'\cup a).
$$
Then $Z\prec \mathcal{A}^*$,  $Z$ is countable and $Y'\subseteq Z\subseteq M_i$. By
equation \eqref{chain}, $Z\leq Y$. 

\smallskip

Finally, notice that
$\sup(Z\cap\mu)=\sup(M_i\cap\mu)\in S_\xi$ (i.e., in $S_{g^{-1}(x)}$): To show this,  first note that $\sup(Z\cap\mu)\leq \sup(M_i\cap\mu)$ simply because $Z\s M_i$. For the converse $a\s Z\cap \mu$ and $a$ is unbounded in $\sup(M_i\cap \mu)$, ergo $\sup(M_i\cap \mu)=\sup(a)\leq \sup(Z\cap \mu)$.

\smallskip

All in all this shows that $Z\leq Y$ and 
$Z\in E_x$, as desired.\footnote{Notice that we only required $Z\leq Y$.
If we required $Z\leq Y'$ then, since $\mu\in Y'$, we would have
$Z\cap\mu=Y'\cap\mu$. However,  $\mathrm{Hull}^{{\mathcal{A}^*}}(Y'\cup a)$ adds new ordinals below $\mu$.}    
\end{proof}

Back in $V[K]$, take a condition $Z\in E_x\cap K$ and $z,g,\zeta,\mu,\vec S$
witnessing it.

All these objects belong to $\mathcal{X}$ (as $Z\cap V_\Theta\s \mathcal{X}$) and
$\mathcal{X}\cap\mu=Z\cap\mu$, so $$\sup(\mathcal{X}_*\cap \mu)=\sup(\mathcal{X}\cap \mu)=\sup(Z\cap \mu)\in S_{g^{-1}(x)}=S_\xi,$$
where $\xi<\zeta$ is the unique ordinal such that $g(\xi)=x$.

\smallskip

We are now reading to represent $x$ and conclude that $x\in \mathrm{range}(k_G)$.

Let $h\colon [\mu]^\omega\to\sigma(M)$ be given by
$
 h(z):=g(\alpha)$ provided $\sup(z)\in S_\alpha$ and $g(\alpha)\in\sigma(M)$; otherwise $h(z)$ takes any other default value in $\sigma(M)$. Notice that this definition is well-posed in that members of $\vec{S}$ are disjoint.

 \smallskip

Notice two things. First, $h\in \mathcal{X}$ since all the parameters in its
definition belong to $\mathcal{X}$. Second, the Mostowski collapse $\pi([\mu]^\omega)\in G$ since
$\mathcal{X}_*\cap\mu\in[\mu]^\omega$. Thus $\bar h$ is one of the
functions used to form $\mathrm{Ult}(M,G)$, and we can compute
$$
 k_G([\bar h]_G)=\sigma(\bar h)(\sigma``\bar\mu)
      =h(\mathcal{X}_*\cap\mu)=g(\xi)=g(g^{-1}(x))=x.\footnote{To justify the second equality we used Claim~\ref{claim: equality in the generic filter}.}
$$
This proves surjectivity of $k_G$ in this second case.
\end{proof}

Let us now prove the key equality:
$$\overline{\mathcal{X}}[G]_{\overline{\lambda^{++}}}=V[H]_{\overline{\lambda^{++}}}. 
$$

    We break the proof into two claims: \begin{claim}
          $V_\Theta\s \overline{\mathcal{X}}[G]$ and $\mathcal{X}_*\in \overline{\mathcal{X}}[G]$. In particular, $V[H]_{\Theta}\s \overline{\mathcal{X}}[G]$.
    \end{claim}
    \begin{proof}[Proof of claim]
   The first claim was already established. For the second,  Lemma~\ref{lemma:computation transitive collapse} gives $\overline{\mathcal{X}_*}\in \overline{\mathcal{X}}$ and  Lemma~\ref{lemma: key ultrapower} gives $\sigma(\overline{\mathcal{X}_*})=\mathcal{X}_*\in \overline{\mathcal{X}}[G]$.

    \smallskip

    To prove the last claim, observe that $H$ is  definable from $\overline{\mathcal{X}_*}$ via
    $$H=\{Y\in {\mathbb{X}_*}\mid Y\cap V_{\delta(Y)}=\mathcal{X}_*\cap V_{\delta(Y)}\}.$$
    Ergo, $V_\Theta[H]\s \overline{\mathcal{X}}[G]$. But $V_\Theta[H]=V[H]_\Theta$, which completes the proof. 
    \end{proof}

  \begin{claim} $\overline{\mathcal{X}}[G]_{\overline{\lambda^{++}}}\s V[H]_{\overline{\lambda^{++}}}$
  \end{claim}
  \begin{proof}[Proof of claim]
Our claim is equivalent to
$$\overline{\mathcal{X}}_{\overline{\lambda^{++}}}[G]\s V_{\overline{\lambda^{++}}}[H].$$
First, $\overline{\mathcal{X}}_{\overline{\lambda^{++}}}=(V_{\overline{\lambda^{++}}})^{\overline{\mathcal{X}}}=\pi[\mathcal{X}\cap V_{{\lambda}^{++}}]=\pi[\mathcal{X}_*\cap V_{\lambda^{++}}]$. Clearly, the latter is in $V[H]$ because $\mathcal{X}_*\in V[H]$ and this is just the transitive collapse.

\smallskip

So, it suffices to check that $G\in V[H]$.  For this  thing remember that
$$G=\{a\in \overline{\mathbb{P}}\cap \overline{\mathcal{X}}_*\mid \mathcal{X}_*\cap \bigcup \sigma(a)\in \sigma(a)\}.$$
Thus, $G$ is definable from $\overline{\mathcal{X}_*}$ and the inverse map $\sigma\restriction \overline{\mathcal{X}}_*\colon \overline{\mathcal{X}}_*\to \mathcal{X}_*$. Since $\mathcal{X}_*\in V[H]$ it follows that  $G\in V[H]$.  
  \end{proof}
  Combining both claims we conclude the lemma.
\end{proof}
At this point, using the ideas given in \S\ref{sec: the idea}, we obtain Theorem~\ref{thm:Magidorsconjectureisfalse}.

\section{Tower sealing and the failure of the $\mathrm{Ultimate}$-$L$ conjecture}
The main application of Theorem~\ref{thm:Magidorsconjectureisfalse} regards sealing of the  universally Baire sets. Sealing was first discovered by Woodin (see e.g. \cite{ims}) and later works of Steel \cite{steelderived},  Sargsyan--Trang \cite{SargTran, LargestSuslin} and Müller--Sargsyan \cite{SargMuller} have enriched its theory. 

\smallskip

In this section we show that tower sealing follows from a proper class of Woodin cardinals and a supercompact cardinal, thus solving the primary question in the field. As a consequence, we will derive the failure of Woodin's $\mathrm{Ultimate}$-$L$ conjecture:

\begin{definition}[{\cite{FengMagWoo}}]\label{def:UB}
A set $A\s \mathbb{R}$ is called \emph{universally Baire} ($\mathrm{uB}$) if for all topological spaces $X$ and all continious functions $f\colon X\to \mathbb{R}$ the set $f^{-1}[A]$ has the property of Baire in the topological space $X$.   

The collection of all $\mathrm{uB}$ sets will be denoted by $\uB$.
\end{definition}
As usual, given a tree $T$ on $\omega\times \alpha$ one the projection of $T$ is
$$p[T]:=\{x\in\mathbb{R}\mid\exists y\in\alpha^\omega\,
\forall n<\omega\ ((x\restriction n,y\restriction n)\in T)\}.$$
A key fact about $\uB$ is the following characterization:

\begin{theorem}[{\cite{FengMagWoo}}]
The following are equivalent for $A\s \mathbb{R}$:
\begin{enumerate}
    \item $A\in \uB$; 
    \item Given a forcing poset $\mathbb{Q}$ and a set of reals $A\s \mathbb{R}$, a pair of trees
$T_0,T_1$ on $\omega\times\alpha$, for some ordinal $\alpha$, 
\emph{$\mathbb{Q}$-complement $A$} if
\begin{itemize}
    \item $ p[T_0]=A$ and $p[T_1]=\mathbb{R}\setminus A$;
    \item $\one\Vdash_{\mathbb{P}}p[\check T_0]=\mathbb{R}\setminus p[\check T_1]$.
\end{itemize}
\end{enumerate}
\end{theorem}

\begin{lemma}\label{lemma:preservation}
If $\mathbb{Q}$ is a poset that does not add  reals then $\one\forces_{\mathbb{Q}}\uB\subseteq\uB_{\dot{G}}.$
\end{lemma}
\begin{proof}
Let $G\subseteq\mathbb{Q}$ be a $V$-generic filter and $A\in\uB$. We show that $A\in\uB_G$.

Let $\mathbb{S}\in V[G]$ be a poset and let $\dot{\mathbb{S}}\in V$ be a $\mathbb{Q}$-name with $\dot{\mathbb{S}}_G=\mathbb{S}$. We may assume that $\one\forces_{\mathbb{Q}}``\dot{\mathbb{S}}$ is a poset''. Applying in $V$ the universal Baireness of $A$ to $\mathbb{Q}*\dot{\mathbb{S}}$, we find trees $T_0,T_1\in V$ on $\omega\times\alpha$ such that
\begin{enumerate}
    \item $p[T]=A$ and $p[T_1]=\mathbb{R}\setminus A$;
    \item $\one\forces_{\mathbb{Q}*\dot{\mathbb{S}}}p[\check{T}_0]=\mathbb{R}\setminus  p[\check{T}_1]=\mathbb{R}$.
\end{enumerate}
We claim that $T_0$ and $T_1$ witness in $V[G]$ that $A$ is $\mathrm{uB}$ with respect to $\mathbb{S}$.

\begin{claim}
$p[T_0]^{V[G]}=A$ and $p[T_1]^{V[G]}=\mathbb{R}\setminus A$.
\end{claim}
\begin{proof}[Proof of claim]
Let $x\in \mathbb{R}$.\footnote{Since $\mathbb{Q}$ adds no reals there is no ambiguity here.} Then, the $x$-section of $T$,  $$T_x:=\{t\in \alpha^{<\omega}\mid (x\restriction|t|, t)\in T\},$$ is in $V$. The ill-foundedness of a tree is absolute between $V$ and $V[G]$. Hence $x\in p[T_0]^{V[G]}$ if and only if $x\in p[T_0]^{V}=A$. The same applies to $T_1$.
\end{proof}

\begin{claim}
In $V[G]$, $\one\forces_{\mathbb{S}}``p[\check{T}_0]\cup p[\check{T}_1]=\mathbb{R}$ and $p[\check{T}_0]\cap p[\check{T}_1]=\emptyset$''.
\end{claim}
\begin{proof}[Proof of claim]
Let $H\subseteq\mathbb{S}$ be a $V[G]$-generic filter. Then,  by clause~(2), $$V[G][H]\models p[T_0]\cup p[T_1]=\mathbb{R}.$$

As for disjointness, consider the tree
$$T_0\otimes T_1:=\{(s,t,u)\mid |s|=|t|=|u|\,\wedge\,(s,t)\in T_0\,\wedge\,(s,u)\in T_1\}.$$
A branch through $T_0\otimes T_1$ is a triple $(x,f,g)$ with $(x,f)\in[T_0]$ and $(x,g)\in[T_1]$, so $p[T_0]\cap p[T_1]=\emptyset$ if and only if $T_0\otimes T_1$ is well-founded. However, $T_0\otimes T_1$ is well-founded in $V$, hence also in $V[G][H]$.
\end{proof}
Combining the two claims, $T_0$ and $T_1$ witness in $V[G]$ that $A$ is universally Baire with respect to $\mathbb{S}$. Therefore, $A\in\uB_G$, as needed.
\end{proof}

Our goal is to prove  that the theory
$$``\text{$\mathrm{ZFC}\;\wedge\,$There is a proper class of Woodin cardinals}"$$
proves \emph{Tower Sealing} for the class of universally Baire sets:

\begin{theorem}[Tower Sealing]\label{thm:sealing}
Suppose that $\delta$ is a supercompact  and that there is a
proper class of Woodin cardinals. Let $\mathbb{P}\in\{\mathbb{P}_{<\delta},\mathbb{Q}_{<\delta}\}$. Then,
$$
             \one\Vdash_{\mathbb{P}}
             j(\check\Gamma^\infty)=\Gamma^\infty_{\dot J}.
$$
\end{theorem}

From Definition~\ref{def:UB} it is clear that the property $$\text{$``A\s \mathbb{R}$ is universally Baire''}$$ is $\Pi_2$ with parameters $A$ and $\mathbb{R}$. Thus, considering the formula  $$\text{$\varphi(x,\mathbb{R})\equiv ``\forall y\in x\, (y\s \mathbb{R}$ and $y$ is universally Baire)''}$$ we also obtain a  $\Pi_2$ formula with parameter $\mathbb{R}$. 

\smallskip

Let $a:=(\uB)^V$ and $\varphi(x,\mathbb{R})$. By Lemma~\ref{lemma:preservation}, $V\models \square_{\omega_1}\varphi(a,\mathbb{R})$. Therefore,
$$V[J]\models \varphi(j(a), j(\mathbb{R}))$$
for all generic $J\s \mathbb{P}$ for either of the towers (by virtue of Theorem~\ref{thm:Magidorsconjectureisfalse}).

Let $j\colon V\to M\s V[J]$ be the associated tower elementary embedding. Unwrapping the meaning of the above  we conclude that  every set $x\in j((\uB)^V)$ is a subset of $j(\mathbb{R}^V)=\mathbb{R}^M=\mathbb{R}^{V[J]}$ and is universally Baire in the parent generic extension $V[J]$. Therefore, we conclude, $$j((\uB)^V)\s (\uB)^{V[J]}.$$
\begin{remark}
   Notice that for this inclusion we have just used the fact that  $\delta$ is supercompact, which suffices to invoke the $\Pi_2$-maximality of the tower. 
\end{remark}
 To get the opposite inclusion, $(\uB)^{V[J]}\s j((\uB)^V)$, we use the additional hypothesis of a proper class of Woodin cardinals and invoke \cite[Corollary 4.6]{steelderived}. All in all, we obtain Theorem~\ref{thm:sealing}.

 \smallskip

 Theorem~\ref{thm:sealing} is a shift in paradigm in the prospects of the Inner Model Program. Let us recall Woodin's  $V=\mathrm{Ultimate}$-$L$ axiom and his $\mathrm{Ultimate}$-$L$ conjecture:
 \begin{definition}[Woodin, \cite{ims}]
    $V=\mathrm{Ultimate}$-$L$  asserts:
     \begin{enumerate}
         \item There is a proper class of Woodin cardinals.
         \item For a $\Sigma_2$ sentence $\varphi$, if $\varphi$ holds then there exists $A\in \uB$ such that 
         $$\HOD^{L(A,\mathbb{R})}\models \varphi.$$
     \end{enumerate}
 \end{definition}
 \begin{conjecture*}[Woodin, The $\mathrm{Ultimate}$-$L$ Conjecture]
 The theory $$\text{$\mathrm{ZFC}+``$There is an extendible cardinal''}$$ proves the existence of a cardinal $\delta$ and an inner model $N$ that is a weak extender model for the supercompactness of $\delta$  which satisfies the following:
 \begin{enumerate}
     \item $N\models ``V=\mathrm{Ultimate}$-$L$".
     \item $N$ has the $\delta$-genericity property.
 \end{enumerate}
\end{conjecture*}
 Woodin has shown that $V=\mathrm{Ultimate}$-$L$ has several important consequences upon the structure of the universe of sets. For instance, it implies $\mathrm{CH}$, $V=\HOD$ and Goldberg's \emph{Ultrapower Axiom}, $\mathrm{UA}$ \cite{Goldberg}, among many others. In addition, if Woodin's \emph{Ultimate}-$L$ conjecture were to hold, there would be a \emph{fine structural} inner model of the set-theoretic universe that would nevertheless be rich enough so as to capture  all the large cardinals available in the universe. Essentially, the proof of the {Ultimate}-$L$ conjecture would complete the \emph{Inner Model Program}, thus realizing Gödel's dream of having intrinsic justifications for all large cardinal notions.

\smallskip

In \cite[Remark 4.4]{ims}, Woodin asks if the  \emph{Sealing Theorem}  is provable from a proper class of Woodin cardinals and a supercompact cardinal. He also remarks that if $V=\mathrm{Ultimate}$-$L$ holds then $$L(\mathbb{R},\uB)\models \mathrm{AC},\footnote{In fact, he shows that there is a well-ordering of $\mathbb{R}$ that is $\Sigma_1$-definable $\mathbb{R}$ in the structure $\langle H_{\mathfrak{c}^+},\in,\uB\rangle$.}$$
and, in particular, $\uB\neq L(\mathbb{R},\uB)\cap \mathcal{P}(\mathbb{R})$. 

\smallskip

As an immediate corollary of our Theorem~\ref{thm:sealing},  we show that Tower Sealing  is provable form a supercompact and a proper class of Woodin cardinals:
\begin{theorem}\label{thm:sealing2}
    Suppose that $\delta$ is a supercompact cardinal and there is a proper class of Woodin cardinals. Let $J\s \mathbb{Q}_{<\delta}$ be generic over $V$. Then, $$\uB=L(\mathbb{R},\uB)\cap \mathcal{P}(\mathbb{R}).$$
\end{theorem}
\begin{proof}
   Let $H\s \Col(\omega,{<}\delta)$ be a $V$-generic filter such that $\mathbb{R}^{V[J]}=\mathbb{R}^{V[H]}$ and $\uB_J=\uB_H$.  By the Weak Sealing Theorem (see \cite[Theorem~4.9]{ims}), $$\uB_H=L(\mathbb{R}^{V[H]}, \uB_H)\cap \mathcal{P}^{V[H]}(\mathbb{R}^{V[H]}).$$
   Therefore, by the previously mentioned agreement,
   $$\uB_J=L(\mathbb{R}^{V[J]},\uB_J)\cap \mathcal{P}^{V[J]}(\mathbb{R}^{V[J]}).$$
  From our  Theorem~\ref{thm:sealing} we conclude $$\text{$M\models ``\uB=L(j(\mathbb{R}),\uB)\cap \mathcal{P}(j(\mathbb{R}))$"}.$$
   But now, by elementarity,  $\uB=L(\mathbb{R},\uB)\cap \mathcal{P}(\mathbb{R})$.
\end{proof}
\begin{cor}[$V=\mathrm{Ultimate}$-$L$]\label{cor:UltimateL} There is no supercompact cardinal.   
\end{cor}
\begin{proof}
Assume $V=\mathrm{Ultimate}$-$L$ –– in particular, there is a proper class of Woodin cardinals.  Woodin shows that if $V=\mathrm{Ultimate}$-$L$ then $L(\mathbb{R},\uB)\cap \mathcal{P}(\mathbb{R})$ is not the collection of uB sets. However, Theorem~\ref{thm:sealing2} shows that the theory ``There is a supercompact cardinal and a proper class of Woodin cardinals'' proves the opposite. A contradiction. 
\end{proof}
The following conjecture is due to Woodin and has played a major role, for the last 25 years, in the program of building an $L$-like inner model accomodating a supercompact cardinal:
\begin{conjecture*}[Woodin, The $\mathrm{Ultimate}$-$L$ Conjecture]
 The theory $$\text{$\mathrm{ZFC}+``$There is an extendible cardinal''}$$ proves the existence of a cardinal $\delta$ and an inner model $N$ that is a weak extender model for the supercompactness of $\delta$,  which satisfies the following:
 \begin{enumerate}
     \item $N\models ``V=\mathrm{Ultimate}$-$L$".
     \item $N$ has the $\delta$-genericity property.
 \end{enumerate}
\end{conjecture*}
\begin{cor}
The $\mathrm{Ultimate}$-$L$ Conjecture fails.   
\end{cor}
\begin{proof}
Suppose the $\mathrm{Ultimate}$-$L$ Conjecture holds. Then, the theory
$$\text{$``\mathrm{ZFC}\;\wedge\;$There is an extendible cardinal"}$$
proves the existence of an inner model $N$ that satisfies $V=\mathrm{Ultimate}$-$L$ and that is a \emph{weak extender model} for the supercompactness of some cardinal $\delta$. In particular,  $N\models ``V=\mathrm{Ultimate}$-$L\,\wedge\text{$\delta$ is supercompact"}$. But Corollary~\ref{cor:UltimateL} rules this out. 
\end{proof}

\section*{Acknowledgements and AI disclosure}
 No use of AI was made in the completion of this paper.  The author is indebted to Gabe Goldberg, Menachem Magidor, Grigor Sargsyan, Boban Velickovic and Hugh Woodin for an incisive reading of earlier versions of this manuscript and for providing several constructive feedback. The author is also very grateful for the encouragement and advice offered by these colleagues.   This research 
was supported by a 2026 Leonardo Grant for Scientific Research and Cultural Creation from the BBVA Foundation \includegraphics[width=0.1\linewidth]{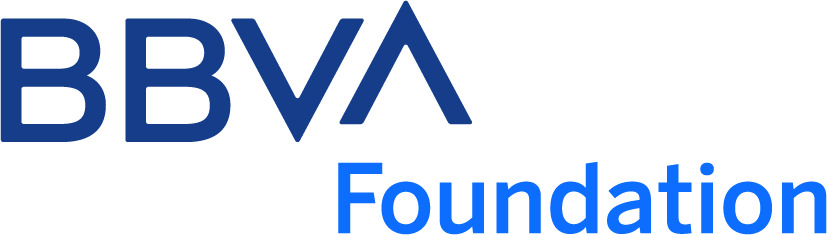} \footnote{The BBVA Foundation accepts no responsibility for the opinions, statements and contents included in the project and/or the results thereof, which are entirely the responsibility of the authors.}, by project  PID2023-147428NB-I00 from the Spanish Government and by the Alexander von Humboldt Foundation\includegraphics[width=0.08\linewidth]{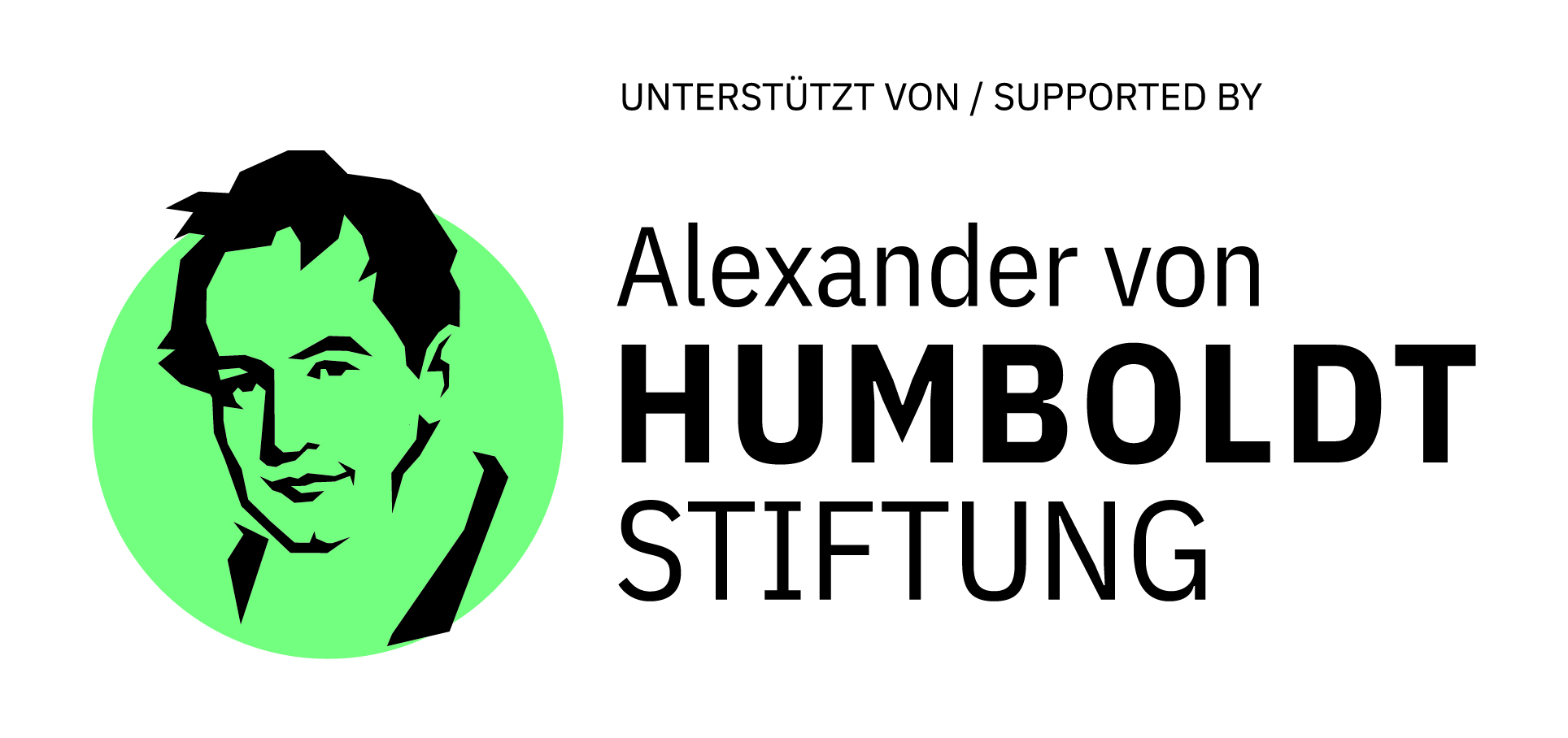}.

\bibliographystyle{alpha} 
\bibliography{biblio}
\end{document}